\documentclass[reqno]{amsart}

\usepackage{enumerate}
\usepackage{centernot}
\usepackage{mathtools}
\usepackage{stmaryrd}
\usepackage{float}
\usepackage{amssymb}
\usepackage{graphicx}
 \usepackage{amsfonts}
\usepackage{microtype} 
\usepackage{tikz-cd}
\usepackage[symbol]{footmisc}
\usepackage[english]{babel}
\usepackage[pagewise]{lineno}
\usepackage{blindtext}
\usepackage{kantlipsum}
\usepackage{array}
\usepackage{mathrsfs}
\usepackage{csquotes}

     \newtheorem{innercustomprop}{Proposition}
\newenvironment{customprop}[1]
{\renewcommand\theinnercustomprop{#1}\innercustomprop}
  {\endinnercustomprop}

\newtheorem{theorem}{Theorem}

\newtheorem{proposition}[theorem]{Proposition}
\newtheorem{lemma}[theorem]{Lemma}
\newtheorem{corollary}[theorem]{Corollary}
\theoremstyle{definition}
\newtheorem{definition}[theorem]{Definition}
\newtheorem{remark}[theorem]{Remark}

\usepackage{hyperref}
\hypersetup{
colorlinks   = true, 
urlcolor     = oxfordblue, 
linkcolor    = oxfordblue, 
citecolor   = phthalogreen 
}

\usepackage[style=alphabetic, url = false, eprint=false, maxnames=10]{biblatex}
\numberwithin{equation}{section}
\definecolor{oxfordblue}{rgb}{0.0, 0.13, 0.28}
\definecolor{phthalogreen}{rgb}{0.07, 0.21, 0.14}

\newcommand\numberthis{\addtocounter{equation}{1}\tag{\theequation}}

\makeatletter
\newsavebox\myboxA
\newsavebox\myboxB
\newlength\mylenA
\newcommand*\xoverline[2][0.70]{%
	\sbox{\myboxA}{$\m@th#2$}%
	\setbox\myboxB\null
	\ht\myboxB=\ht\myboxA%
	\dp\myboxB=\dp\myboxA%
	\wd\myboxB=#1\wd\myboxA
	\sbox\myboxB{$\m@th\overline{\copy\myboxB}$}
	\setlength\mylenA{\the\wd\myboxA}
	\addtolength\mylenA{-\the\wd\myboxB}%
	\ifdim\wd\myboxB<\wd\myboxA%
	\rlap{\hskip 0.8\mylenA\usebox\myboxB}{\usebox\myboxA}%
	\else
	\hskip -0.5\mylenA\rlap{\usebox\myboxA}{\hskip 0.5\mylenA\usebox\myboxB}%
	\fi}
\makeatother

\usepackage{hyperref}
\usepackage{cleveref}
\usepackage{theoremref}
\usepackage{lmodern}

\let\geq\geqslant

\DeclareMathOperator*{\symp}{Sp}

\newcommand\interint[2]{\left\llbracket 1, 5\right\rrbracket}

{\end{tcolorbox}}

\renewcommand{\sp}{\ensuremath{\mathfrak{sp}}}

\newcommand{\mU}{\ensuremath{\mathcal{U}}}

\newcommand{\mT}{\ensuremath{\mathcal{T}}}
\newcommand{\mS}{\ensuremath{\mathcal{S}}}

\newcommand{\mG}{\ensuremath{\mathcal{G}}}

\newcommand{\mY}{\ensuremath{\mathcal{Y}}}
\newcommand{\mN}{\ensuremath{\mathcal{N}}}
\newcommand{\mL}{\ensuremath{\mathcal{L}}}

\newcommand{\mR}{\ensuremath{\mathcal{R}}}

\newcommand{\mI}{\ensuremath{\mathcal{I}}}

\renewcommand{\sp}{\ensuremath{\mathfrak{sp}}}

\newcommand{\mane}{Ma\~n\'e\ }

\usepackage{boondox-calo}

\DeclareMathOperator{\spann}{span}
\DeclareMathOperator{\Adm}{Adm}
\usepackage{bm}

    \title
    [A Franks' Lemma at first-order for $C^2$ Hamiltonians]{A Franks' Lemma at first-order for $C^2$ Hamiltonian flows: convex and non-convex settings}
    \author{Shahriar Aslani}
    \address{48 University Ave.
    Jeffery Hall
    Kingston, ON K7L 3N6
    Canada}
    \email{s.aslani@pm.me}

\begin{document}

    \begin{abstract}
        We study Franks' lemma for a $C^2$ Hamiltonian $H:T^*M \to \mathbb{R}$, with respect to magnetic-plus-potential perturbation $H(q,p)+\langle F(q),p \rangle +u(q)$, where $u\in C^2(M)$ and $F$ belongs to the set of $C^2$ vector fields defined on $M$. This type of perturbation preserves the fiberwise Hessian, and our study covers both convex and non-convex (fiberwise non-degenerate) Hamiltonians.  
    \end{abstract}
     \maketitle
    \section{Introduction}
            Franks' lemma, originally stated for $C^1$ diffeomorphisms on a smooth manifold, is among the most essential tools that have been used in the proof of $C^1$ structural stability conjecture \cite{Mane1987}, and $C^1$ closing lemma \cite{Pugh1967TheCL}. 
            
        \begin{customprop}{A}[Franks' Lemma]
        Assume that a finite set of points \\$S=\{\mathcal{q}_1,\mathcal{q}_2, \hdots, \mathcal{q}_m\}$ are given on a smooth compact Riemannian manifold $M$ of dimension $ \dim (M) \geq 2$. Given a $C^1$ diffeomorphism $\varphi :M \to M$, there exists $\bar{\epsilon}>0$, such that, for all $\epsilon \in (0 ,\bar{\epsilon})$, there exists $\delta_\epsilon>0$ such that if 
            \begin{align*}
                &\lVert L_i - D_{\mathcal{q}_i}\varphi \rVert_{op} < \delta_\epsilon, \quad \text{for all $i \in \{1,2,\hdots,m\}$}, \\ 
                & \text{for given isomorphisms $L_i:T_{\mathcal{\mathcal{q}}_i}M \to T_{\varphi(\mathcal{q}_i)}M$}, \\ 
                & \text{where $\lVert .\rVert_{op}$ is the operator norm induced by the Riemannian metric},
            \end{align*}
        then there exists a $C^1$ diffeomorphism $\psi:M \to M$ such that for all $i \in \{1,2, \hdots,m\}$ 
      \begin{itemize}
          \item    $\psi(\mathcal{q}_i)=\varphi(\mathcal{q}_i)$
          \item $D_{\mathcal{q_i}}\psi=L_i$,
      \end{itemize}
      moreover, $$\lVert \varphi -\psi \rVert_{C^1} < \epsilon,$$ where $\lVert .\rVert_{C^1}$ is the $C^1$ norm.
    \end{customprop}
        It is more challenging to derive analogues of the Franks' lemma for geodesic or Hamiltonian flows. Because, the perturbed flow must remain within the same class of systems, satisfying specific properties such as being symplectic. 
        
        Also, the method of perturbation of the system is not always the same. For example, Frank's lemma for conformal perturbation of smooth geodesic flows is obtained in \cite{Cont10} to study topological entropy of perturbed Riemannian metrics. The lemma was later extended to smooth convex Hamiltonian flows in the sense of \mane perturbation \cite{LRR16}. 
        Perturbation schemes in various contexts will be explained in the following subsection. 
         
        Weak versions of Franks' lemma for smooth Hamiltonian flows are applied in the proof of bumpy metric theorems in different contexts, see \cite{RR12, Aslanithesis, ShahriarAslani2025JMD, ShahriarAslani2026JMD}.

    \subsection{Franks' lemma for Hamiltonian flows}
        Let $\theta(t) \in H^{-1}(c)$ be a non-stationary orbit of the Hamiltonian vector field of $H:T^*M \to \mathbb{R}$ defined on the cotangent bundle of a smooth manifold. If $\Lambda_0$ and $\Lambda_T$ are two transverse sections to $\theta$ at $t=0$ and $t=T$, the transition map 
        $$
            \mT: \Lambda_0 \cap H^{-1}(c) \to \Lambda_T \cap H^{-1}(c),
        $$ 
        is defined in a neighbourhood of $\theta(0)$ in $\Lambda_0 \cap H^{-1}(c)$, and it maps $x$ to where the image of $x$ under the Hamiltonian flow intersects $\Lambda_T$ for the first time. 

        We perturb a linearized transition map by \textit{magnetic-plus-potential Hamiltonians}. Our goal is to prove that the perturbed linearized transition map reaches an open neighbourhood (of the unperturbed image) in the set of symplectic linear maps. 

        A \textit{potential} is a Hamiltonian defined on $T^*M$ that is constant along each fiber. The set of $C^2$ potentials is algebraically isomorphic to $C^2(M)$. Perturbing a Hamiltonian by adding a potential is referred to as \textit{\mane perturbation}.
        
        Franks' lemma in the sense of \mane perturbation is studied for smooth convex Hamiltonians in \cite{LRR16} (see also \cite{Lazrag2014ControlTA}). The study is based on a second-order geometric controllability result in the set of symplectic linear maps, see proposition 2.2 of \cite{LRR16}. As we mentioned, \cite{Cont10} developed a Frank's lemma a la \mane for geodesic flows, see section 7. Note that conformal perturbation of a Riemannian metric relates to \mane perturbation of its dual Hamiltonian; this relation is fully explained in \cite{Aslani_2025}, see page 5. 
        
        A Hamiltonian is convex in fiber direction (\text{convex} in brief) if $\partial_{pp}^2H(x)$ is positive-definite for all $x \in T^*M$. We call a Hamiltonian \textit{non-convex} if $\partial_{pp}^2H(x)$ is non-degenerate and not positive-definite.  
        
        Franks' lemma for smooth non-convex Hamiltonians is not achieved in the sense of \mane; although, a weak version of the lemma is obtained in \cite{ShahriarAslani2025JMD}, theorem 1.

        A Hamiltonian $H:T^*M \to \mathbb{R}$ defined as $H(q,p)=\langle F(q),p \rangle$ is called \textit{magnetic}, where $F$ belongs to $\mathcal{X}(M)$, the set of $C^2$ vector fields on $M$, and $\langle .,. \rangle$ is the natural pairing.
        
          A \textit{magnetic flow} refers to the dynamics subjected to a Hamiltonian \\ $H(q,p)=\lVert p \rVert_q +\langle F(q),p \rangle$, where $\lVert p \rVert_q $ is the Legendre dual of a Riemannian metric.  \\ 
        It is convenient to perturb magnetic flows with a magnetic Hamiltonian as the perturbed system will also be a magnetic flow.
        Franks' lemma for magnetic flows is addressed in \cite{arbieto2016genericpropertiesmagneticflows}, theorem 1.3. 

        We call $\langle F(q),p \rangle +u(q)$ a \textit{magnetic-plus-potential Hamiltonian}on $T^*M$, where $F \in \mathcal{X}(M)$ and $u \in C^2(M)$. Such a perturbation have never been noticed throughout the literature prior to this paper. \\ Concerned with the Franks' lemma--especially in the non-convex setting--this type of perturbation displays significant features. See Propositions \ref{generic} and \ref{pert.Gamma} below and how they imply Corollary \ref{cor.9}. 
        
        A significance of magnetic-plus-potential perturbation is that it preserves the fiberwise Hessian. In other words, $\partial^2_{pp}\big(H+\langle F(q),p\rangle+u(q)\big)=\partial_{pp}^2H(q,p)$. Therefore, if $H$ is convex (or non-convex) so is its perturbation.

        Another motivation to consider magnetic-plus-potential perturbation--both in convex and non-convex settings--is that with current methods, Franks' lemma (and also its weaker versions like theorem 1 of \cite{ShahriarAslani2025JMD}) are out of reach for $C^r$ Hamiltonians when $r<5$, if one restricts to \mane perturbation only or magnetic perturbation alone. This is due to a technical reason explained in Remark \ref{remark15} below.

        \subsection{Statement of the main results}
        In order to perturb a transition map, we need to preserve the orbit; and to do so, we  restrict to admissible perturbations: 
       \begin{definition}\label{adm}
            Let $H:T^*M \to \mathbb{R}$ be a $C^2$ Hamiltonian such that $\partial^2_{pp}H(q,p)$ is non-degenerate for all $(q,p) \in T^*M$. Let $\theta(t):[0,T] \to T^*M$ be a non-stationary orbit of $H$. We say a Hamiltonian $K(q,p)$ defined on $T^*M$ is admissible with respect to $\theta$ if the Hamiltonian vector field of $H+K$ admits $\theta$ as its orbit. 
        \end{definition}
            Let $\theta(t)=\big(Q(t),P(t)\big):[0,T] \to \mathbb{R}$ be a non-stationary Hamiltonian orbit. A time $t_0 \in [0,T]$ is called \textit{neat} if $\dot{Q}(t_0)\ne 0$, and $Q(t_0)$ is not a self-intersection point of $Q$. Then, $Q(t_0)$ is called a \textit{neat point}. 

            Non-neat orbits exists for the convex Hamiltonians see \cite{Seifert,kolozov,Weinstein78}; also see \cite{aslani2026eliminatingreversibleorbits} where we proved that, for classical Hamiltonians, such orbits can be removed by a generic magnetic perturbation. 

            Perturbation around a non-neat point gives rise to a further complication discussed in \cite{ShahriarAslani2025JMD,Ber24}, see Remark \ref{remark16} below.

            Non-neat orbits have not been studied in the non-convex case, and at the same time there is no convincing reason to rule them out. 

            In both convex and non-convex cases, the set of neat times are open in $[0,T]$, see Lemma \ref{neatopen}. An orbit that admits a neat point is called a \textit{neat orbit}. 
            
        \begin{theorem}[convex case]\label{thmconvex}
            Let $M$ be a smooth manifold of dimension $d+1$, where $d \in \mathbb{Z}^+$. Assume that $H:T^*M \to \mathbb{R}$ is a $C^2$ convex Hamiltonian. Let $\theta(t):[0,T] \to T^*M$ be a neat orbit of the Hamiltonian vector field of $H$, and $\theta(t) \in H^{-1}(c)$. Suppose that $\Lambda_0$ and $\Lambda_{T}$ are two transverse section to $\theta(t)$ at $t=0$ and $t= T$ respectively. Let 
                $$
                    \mT_K: \Lambda_0 \cap (H+K)^{-1}(c) \to  \Lambda_T \cap (H+K)^{-1}(c)
                $$
            be the transition map subjected to $\theta$ and the Hamiltonian vector field of $H+K$; where, $K$ belongs to the set of admissible $C^2$ magnetic-plus-potential Hamiltonians with respect to $\theta$. There exists $\delta>0$, and $[t_0,\tau] \subset [0,T]$ such that the mapping 
                \begin{equation*}
                    \mathcal{B}_\delta(0) \cap \Adm_\theta([t_0,\tau]) \ni K \mapsto d\mT_K \in \symp(2d),
                \end{equation*}
                \vspace{-5 mm}\begin{small}
                \begin{align*}
                &\Adm_\theta([t_0,\tau]):=\big\{K(q,p)=\langle F(q),p\rangle+u(q) \quad 
                    \text{is admissible with respect to  $\theta(t)$} 
                        \mid \\ &  \{\theta(t)\mid t \in [0,t_0) \cup (\tau, T]\} \quad \text{is contained in the complement of the support of $K$}\big\},
                \end{align*}
                \end{small}is open, where $\mathcal{B}_\delta(0)$ is the open $\delta$-neighbourhood of $K \equiv 0$ in the set of all $C^2$ magnetic-plus-potential Hamiltonians defined on $T^*M$ equipped with the $C^2$ Withney norm. 
        \end{theorem}
            Given a Hamiltonian $H:T^*M \to \mathbb{R}$, define 
                \begin{equation}\label{Gamma}
                    \Gamma_H:=\Bigg\{(q,p) \mid \det 
                        \begin{bmatrix}
                            \partial^2_{pp}H(q,p) & \big(\partial_pH(q,p)\big)^T \\ 
                            \partial_pH(q,p) & 0 
                        \end{bmatrix}=0
                    \Bigg\}.
                \end{equation}
            We say $H$ is \textit{iso-energetically non-degenerate} at $(q,p)$ if $(q,p) \notin \Gamma_H$.

        \begin{theorem}[non-convex case]\label{thmnonconvex}
                 Let $M$ be a smooth manifold of dimension $d+1$, where $d \in \mathbb{Z}^+$. Assume that $H:T^*M \to \mathbb{R}$ is a $C^2$ Hamiltonian such that $\partial^2_{pp}H(q,p)$ is non-degenerate for all $(q,p) \in T^*M$. Let $\theta(t):[0,T] \to T^*M$ be a neat orbit of the Hamiltonian vector field of $H$, and $\theta(t) \in H^{-1}(c)$. Moreover, suppose that $\theta(t)$ is not contained in $ \Gamma_H$, where $\Gamma_H$ defined in (\ref{Gamma}). If 
                    $$
                        \mT_K: \Lambda_0 \cap (H+K)^{-1}(c) \to  \Lambda_T \cap (H+K)^{-1}(c)
                    $$
                is the transition map with respect to $\theta$ and $H$, then there exists $\delta>0$, and $[t_0,\tau] \subset [0,T]$ such that the mapping 
                \begin{equation*}
                    \mathcal{B}_\delta(0) \cap \Adm_\theta([t_0,\tau]) \ni K \mapsto d\mT_K \in \symp(2d),
                \end{equation*}
                is open, where $\Adm_\theta([t_0,\tau])$ and $\mathcal{B}_\delta(0)$ are introduced in Theorem \ref{thmconvex}.
        \end{theorem}
        Concerned with Theorem \ref{thmconvex} and Theorem \ref{thmnonconvex} above, $\theta$ in particular can be a $T$-periodic orbit. In this case, $\Lambda_0$ and $\Lambda_T$ are the same and the transition map becomes a \textit{Poincar\'e return map}. In this case, changing the transverse section alters the Poincar\'e map only up to conjugacy.
        \subsection{Further discussions about the non-convex case}
          We aim to loosen the assumption of Theorem \ref{thmnonconvex} by a prior generic magnetic-plus-potential perturbation. We will explain the concept of genericity in this setup in more detail in the statements that follow.
          \par 
          \vspace{2mm}
                \noindent \textbf{Assumption 1.} The set $\Gamma_H$ defined in (\ref{Gamma}) is contained in a countable union of submanifolds in $T^*M$ with positive co-dimension that are transverse to the vertical bundle of $T^*M$.

                 If $H:T^*M \to \mathbb{R}$ is convex, then $\Gamma_H$ coincides with $\{(q,p) \mid \partial_pH(q,p)=0\}$. Convexity implies that $\{(q,p) \mid \partial_pH(q,p)=0\}$ is a graph; hence, Assumption 1 automatically holds for convex Hamiltonians. 
        \begin{proposition}[Theorem 3 of \cite{ShahriarAslani2025JMD}]\label{generic}
             Assume that $M$ is a $(d+1)$-dimensional smooth manifold, and let a $C^2$ Hamiltonian $H:T^*M \to \mathbb{R}$ be given such that $\partial^2_{pp}H(q,p)$ is non-degenerate for all $(q,p) \in T^*M$. Suppose that $\Gamma_H$ satisfies Assumption 1 stated above. There exists a $G_\delta$ dense subset $\mathcal{G}_H \subset C^2(M)$ such that for each $u \in \mathcal{G}$, if $\theta(t):[0,T] \to T^*M$ is an orbit of the Hamiltonian vector field of $H+u$, for each $t_1 \in [0,T]$ satisfying $\partial_pH\big(\theta(t_1)\big) \ne 0$ there exists an open interval $I$ containing $t_1$ such that $\theta\big(I \setminus\{t_1\}\big) \notin \Gamma_H$.  
        \end{proposition}
        Although theorem 3 in \cite{ShahriarAslani2025JMD} is stated for smooth Hamiltonians, the same proof holds for $C^2$ Hamiltonians. The smoothness assumption in \cite{ShahriarAslani2025JMD} is due to other elements of the proof in that work, we refer to Remark \ref{remark15} again. 

        As we mentioned before, neat times are open along a non-stationary orbit. This fact is useful for relaxing the assumptions of Theorem \ref{thmnonconvex}. 
        
        \begin{lemma}\label{neatopen}
                   Let $\theta(t):[0,T] \to T^*M$ be a non-stationary orbit of a Hamiltonian $H:T^*M \to \mathbb{R}$. Assume that $\partial^2_{pp}H(q,p)$ is non-degenerate for all $(q,p) \in T^*M$. The set of neat points of $\theta$ is an open subset of $\{\theta(t) \mid t \in [0,T]\}$.  
               \end{lemma}
        Therefore, concerned with Theorem \ref{thmnonconvex}, if Assumption 1 holds for $H$, by a beforehand \mane perturbation we can omit assuming \enquote{$\theta$ is not contained in $\Gamma_H$}:
            \begin{corollary}
                     Assume that $M$ is a $(d+1)$-dimensional smooth compact manifold, $d \in \mathbb{Z}^+$. Let a Hamiltonian $\underline{H}:T^*M \to \mathbb{R}$ be given such that $\Gamma_{\underline{H}}$ satisfies Assumption 1. Let $\mathcal{G}_{\underline{H}} \subset C^2(M)$ be the generic set introduced in Proposition \ref{generic}. Given $u \in \mathcal{G}_{\underline{H}}$, if $\theta(t):[0,T] \to T^*M$ is a neat orbit of the Hamiltonian vector field of \\$H(q,p):=\underline{H}(q,p)+u(q)$ such that $\theta(t) \in H^{-1}(c)$, then there exists $\delta>0$ such that 
                     \begin{equation*}
                    \mathcal{B}_\delta(0) \cap \Adm_\theta([t_0,\tau]) \ni K \mapsto d\mT_K \in \symp(2d),
                    \end{equation*}
                    is open, where 
                        $$
                            \mT_K: \Lambda_0 \cap (H+K)^{-1}(c) \to  \Lambda_T \cap (H+K)^{-1}(c)
                        $$
                    is the transition map discussed in the statement of the Theorem \ref{thmnonconvex}, $\mathcal{B}_\delta(0)$ is introduced in Theorem \ref{thmconvex}.  
            \end{corollary}
            Now, we ask whether Assumption 1 is satisfied after a generic magnetic pertrubation. 
            \begin{proposition} \label{pert.Gamma}
                Let $M$ be a $(d+1)$-dimensional smooth compact manifold, $d \in \mathbb{Z}^+$. Assume that a Hamiltonian $\underline{H}:T^*M \to \mathbb{R}$ is given such that $\partial_{pp}^2\underline{H}(q,p)$ is non-degenerate for all $(q,p) \in T^*M$. Given $x_0=(q_0,p_0) \in T^*M$ there exists an open neighbourhood $U$ of $x_0$ and a $G_\delta$ dense subset $\mathcal{N}_{\underline{H}}(x_0) \subset \mathcal{X}(U)$ such that
                
                $$
                    \Gamma_H \cap U, \qquad \text{where} \quad  H(q,p):=\underline{H}(q,p)+\langle F(q),p \rangle, 
                $$ 
                is either empty or it satisfies Assumption 1 for each $F \in {\mathcal{N}}_{\underline{H}}(x_0)$. 
            \end{proposition}
                We use Proposition \ref{generic} and Proposition \ref{pert.Gamma} to obtain the following. 
            \begin{proposition}\label{finalCor.}
                In the setting of Proposition \ref{pert.Gamma}, for a given $x_0=(q_0,p_0) \in T^*M$ there exists an open neighbourhood $U$ of $x_0$ and an open dense subset $\mN_{\underline{H}}(x_0) \subset \mathcal{X}(U)$  such that, for a given $F \in \mathcal{N}_{\underline{H}}(x_0)$ there exists a $G_\delta$ dense subset $\mathcal{G}_{{\underline{H}}+\langle F(q),p\rangle} \subset C^2(M)$ such that for all $u \in \mathcal{G}_{{\underline{H}}+\langle F(q),p\rangle}$, if $\theta(t):=\phi_H^t(x_0)$, where $\phi_H$ is the Hamiltonian flow of $H(q,p):=\underline{H}(q,p)+\langle F(q),p\rangle+u(q)$, then there exists an open interval $I$ containing $0$ such that $\theta(I) \notin \Gamma_{H+\langle F,p\rangle}$.
            \end{proposition}
                We conclude the corollary below from Theorem \ref{thmnonconvex} and Proposition \ref{finalCor.}. \\ 
                Note that compactness of $M$ is not assumed in Theorems \ref{thmconvex} and \ref{thmnonconvex}; however, we use compactness of $M$ in the proof of Proposition \ref{finalCor.}. So, the corollary below must be stated for a compact base manifold $M$. The reason behind this assumption is the projection map from $T^*M \times \mathcal{X}(M)$ to $\mathcal{X}(M)$ being defined on a Banach space (rather than a Fr\'echet space), see Section 5.
            \begin{corollary} \label{cor.9}
                         Assume that $M$ is a $(d+1)$-dimensional smooth compact manifold. Let a Hamiltonian $\underline{H}:T^*M \to \mathbb{R}$ be a given Hamiltonian such that $\partial^2_{pp}\underline{H}(q,p)$ is non-degenerate for all $(q,p) \in T^*M$. Given $x_0 \in T^*M$, there exists an open set $U$ containing $x_0$, and an open dense subsets $\mathcal{N}_{\underline{H}}(x_0) \subset \mathcal{X}(U)$, and a $G_\delta$ dense subset $\mG_\mathcal{N} \subset C^2(M)$ such that for all $F \in \mathcal{N}_{\underline{H}}(x_0)$ and $u \in \mG_{\mN}$, if 
                         $$H^{-1}(c)\ni \phi^t_H(x_0):[0,T] \to T^*M $$ 
                         is a neat orbit of the Hamiltonian vector field of 
                             $$
                                 H(q,p):=\underline{H}(q,p)+\langle F(q),p\rangle + u(q),
                             $$ 
                         then there exists $\delta>0$ such that 
                     \begin{equation*}
                    \mathcal{B}_\delta(0) \cap \Adm_\theta([t_0,\tau]) \ni K \mapsto d\mT_K \in \symp(2d)
                    \end{equation*}
                    is open, where $\mathcal{B}_\delta(0)$ is introduced in Theorem \ref{thmconvex}, and
                        $$
                            \mT_K: \Lambda_0 \cap (H+K)^{-1}(c) \to  \Lambda_T \cap (H+K)^{-1}(c)
                        $$
                    is the transition map with respect to $\phi^t_H(x_0)$.                     
            \end{corollary}
            Applications of the presented results in Hamiltonian dynamics will be left for future works.
            
    \section{Bilinear control problem} 
    Let $\symp(2d)$ be the set of symplectic $2d \times 2d$ matrices. In this section, we study the \textit{bilinear control problem} 
            \begin{equation}\tag{CP} \label{CP}
                    \begin{aligned}
                        &\dot{X}(t)=Y(t)X(t)+\bigg(\sum_{i=1}^k v_i(t)B_i(t)+\sum_{i=1}^k w_i(t)C_i(t)\bigg)X(t), \quad \text{for a.e. $t \in [0,\tau]$,}  \\ &X(0)=\bar{X} \in \symp(2d), 
                    \end{aligned}
            \end{equation}
        where, $v,w \in L^2\big([0,\tau];\mathbb{R}^k\big)$ and we denote the component functions of $v$ and $w$ by $v=(v_1,v_2, \hdots, v_k)$, and $w=(w_1,w_2,\hdots,w_k)$. Moreover, for each $i \in \{1,2,\hdots,k\}$, given functions $B_i$ and $C_i$ are defined from $[0,\tau]$ to the space of \textit{Hamiltonian matrices} $\sp(2d)$. 
        
        Recall that $\sp(2d)=\{A \in \mathbb{M}(2d) \mid JA  \quad \text{is symmetric}\}$, where $\mathbb{M}(2d)$ denotes the set of all matrices of the size $2d \times 2d$, and 
            $$  
                J=
                    \begin{bmatrix}
                       0 & I \\ 
                       -I & 0
                    \end{bmatrix}. 
            $$
        Note that $\sp(2d)$ coincides with the tangent space of $\symp (2d)$ at identity.  
    \subsection{End-point mapping} Given $v,w \in L^2\big([0,\tau];\mathbb{R}^k\big)$, and $\bar{X} \in \symp (2d)$, the control problem (\ref{CP}) admits a unique maximal solution $X:I \subseteq [0,\tau] \to \symp(2d)$, where $I$ depends on $v,w$, and $\bar{X}$. 

    Denote by 
    $$\mathfrak{C}_{\bar{X}} \subseteq L^2\big([0,\tau];\mathbb{R}^k\big) \times L^2\big([0,\tau];\mathbb{R}^k\big)$$ 
    the set of all pairs of controls $(v,w)$ for which $I=[0,\tau]$. 

    The \textit{end-point mapping} $\mathcal{E}_{\bar{X}}:\mathfrak{C}_{\bar{X}} \to \symp (2d)$ associated with (\ref{CP}) is defined as 
        $$
            (v,w) \mapsto X(\tau).
        $$

        \begin{definition}\label{def.cont}
              Given $\bar{X} \in \symp(2d)$, we say (\ref{CP}) is \textit{controllable at first-order} whenever $\mathcal{E}_{\bar{X}}$ is a submersion at $(v \equiv 0, w \equiv 0)$. 
        \end{definition}

    \subsection{Sufficient conditions for controllability at first-order} We prove the following statement.

    \begin{proposition}\label{prop.cont.1}
        Given $\bar{X} \in \symp (2d)$, let $\mathcal{E}_{\bar{X}}:\mathfrak{C}_{\bar{X}} \to \symp (2d)$ be the end-point mapping associated with the control problem (\ref{CP}) introduced above. For $\ell \in \mathbb{Z}^+$, assuming that $C_i(t)$ and $B_i(t)$ are of class $C^\ell$ \footnote[4]{The importance of this assumption is explained in Remark \ref{remark15}.}, define 
            $$
                \{R^\ell_1\},\{R_2^\ell\}, \hdots, \{R_k^\ell\}:[0,\tau] \to \sp(2d),
            $$
        as  
            \begin{align*}
                R^1_i(t)&:=B_i(t)+C_i(t)\\ 
                R^{\ell +1}_i(t)&:=[R^\ell_i(t),Y(t)]+\dot{R}_i^\ell(t), \qquad i\in\{1,2, \hdots, k\}. \numberthis 
            \end{align*}\label{Rl}If there exists $\bar{t} \in [0,\tau]$ such that 
            \begin{equation}\label{spannn}
                \spann \big\{R^\ell_i(\bar{t}) \mid \ell \in \mathbb{Z}^+, \quad  i \in \{1,2, \hdots, k\}\big\}=\sp(2d),
            \end{equation}
         then (\ref{CP}) is controllable at first order. 
    \end{proposition}
        In above, $[.,.]$ denotes the \textit{Lie bracket}. 
        \begin{proof}
            Let $\frak{X}(t)$ be the solution of (\ref{CP}) when the controls $v$ and $w$ are identically equal to zero. That is to say, $\frak{X}(t)$ solves the following system 
                \begin{align*}
                       \dot{\frak{X}}(t)&=Y(t)\frak{X}(t), \\ 
                        \frak{X}(0)&=\bar{X}.
                \end{align*}
            Also, let $\Phi(t)$ be the solution of the system 
                \begin{align*}
                    \dot{\Phi}(t)&=Y(t)\Phi(t) \\ 
                        \Phi(0)&=I. 
                \end{align*}
        
        Denote by 
            $$
                \mL: \mathfrak{C}_{\bar{X}} \to T_{\frak{X}(\tau)}\symp (2d)
            $$
        the differential at $(v\equiv0,w\equiv0)$ of the end-point mapping subjected to (\ref{CP}). We have 

            \begin{equation}\label{LinearEndPoint}
                \mathcal{L}(\tilde{v},\tilde{w})=\Phi(\tau) \int_0^\tau \Phi^{-1}(s)\bigg(\sum_{i=1}^k \tilde{v}_i(s)B_i(s)+\sum_{i=1}^k \tilde{w}_j(s)C_j(s)\bigg)\frak{X}(s) ds,
            \end{equation}
        where $(\tilde{v},\tilde{w})$ belongs to the tangent space of $\mathfrak{C}_{\bar{X}}$ at $(v,w)$. Note that the tangent space is isomorphic to $\mathfrak{C}_{\bar{X}}$ itself. 

        We endow $T_{\frak{X}(\tau)} \symp(2d)$ with the Frobenius inner product $\langle.,. \rangle$ (also known as Hilbert-Schmidt inner product) defined as $\langle U,V\rangle=U^TV$.

        We prove the contrapositive of the statement. 
            
        Assume that the image of $\mathcal{L}$, i.e. $\mathcal{L}(\mathfrak{C}_{\bar{X}})$, is not  $T_{\frak{X}(\tau)}\symp(2d)$. Then, let $N$ be a given matrix in the orthogonal complement of the image of $\mathcal{L}$. We have, 
            \begin{equation*} \label{annihilation}
                \langle N,  \mL (\tilde{v},\tilde{w}) \rangle=0, \qquad \text{for all} \quad (\tilde{v},\tilde{w}) \in \mathfrak{C}_{\bar{X}}. 
            \end{equation*}
        Therefore, the above equation implies that 
        \begin{small}
        \begin{equation*}
                \sum_{i=1}^{k}\int_{0}^\tau  \tilde{v}_i(s)  \big\langle N,\Phi(\tau)\Phi^{-1}B_i(s)\mathcal{X}(s) \big\rangle ds+\sum_{i=1}^{k}\int_{0}^\tau  \tilde{w}_i(s)\big\langle N,\Phi(\tau)\Phi^{-1}(s)C_i(s)\mathcal{X}(s)\big\rangle ds=0, 
        \end{equation*}
        \end{small}for all $(\tilde{v},\tilde{w}) \in \mathfrak{C}_{\bar{X}}$. \\ 
        So, for $t \in [0, \tau]$,
        \begin{equation*}
            \big\langle N,\Phi(\tau)\Phi^{-1}B_i(t)\mathcal{X}(t) \big\rangle \equiv 0, \quad \text{and} \quad \big\langle N,\Phi(\tau)\Phi^{-1}(s)C_i(s)\mathcal{X}(s)\big\rangle \equiv 0.
        \end{equation*}
        Hence, 
        \begin{equation}\label{FinalVanish}
            \big\langle N,\Phi(\tau)\Phi^{-1}(t)R_i(t)\mathcal{X}(t) \big\rangle \equiv 0, \qquad R_i(t):=B_i(t)+C_i(t). 
        \end{equation}

        Note that  $\frac{d}{dt} \Phi^{-1}(t)=-\Phi^{-1}(t)Y(t)$. By differentiating (\ref{FinalVanish}) with respect to $s$, we have 

            \begin{align*}
                \big\langle N,-\Phi(\tau)\Phi^{-1}(t)Y(t)R_i(t)\mathcal{X}(t) \big\rangle&+\big\langle N,\Phi(\tau)\Phi^{-1}(t)\dot{R}_i(t)\mathcal{X}(t) \big\rangle
                \\&+\big\langle N,\Phi(\tau)\Phi^{-1}(t)R_i(t)Y(t)\mathcal{X}(s) \big\rangle \\ 
                &=\big\langle N,\Phi(\tau)\Phi^{-1}(t)\big([R_i,Y(t)]+\dot{R}_i(t)\big)\mathcal{X}(t) \big\rangle \equiv 0. 
            \end{align*}
            If we define $R^l_i$ as given in (\ref{Rl}), by induction, for all $i \in \{1,2, \hdots,k\}$ and $l \in \mathbb{Z}^+$
                \begin{equation}\label{eq2.5}
                      \big\langle N,\Phi(\tau)\Phi^{-1}(t)R_i^l(t)\mathcal{X}(t) \big\rangle \equiv 0.
                \end{equation}
        
        We conclude the proof by verifying that, for all $t \in [0, \tau]$, 
            \begin{equation}\label{Verification}
                \Phi(t)\Phi^{-1}(\tau)N\frak{X}^{-1}(t) \in \sp(2d).
            \end{equation}
     If (\ref{Verification}) holds, then assumption (\ref{spannn}) and equation (\ref{eq2.5}) imply that $\langle N, N\rangle=0$. 

        Recall that $\Phi(t)=\frak{X}(t)\bar{X}^{-1}$, so $\Phi^{-1}(\tau)=\bar{X}\frak{X}^{-1}(t)$.

        \begin{align*}
            J\Phi(t)\Phi^{-1}(\tau)N\frak{X}^{-1}(t)&=J\frak{X}(t)\bar{X}^{-1}\bar{X}\frak{X}^{-1}(\tau)N\frak{X}^{-1}(t) \\ 
            &=J\frak{X}(t)\frak{X}^{-1}(\tau)N\frak{X}^{-1}(t). \numberthis \label{Verification2}
        \end{align*}
        Since $N \in T_{\frak{X}(\tau)} \symp (2d)$, there exists a symmetric matrix $S$ such that $N=\frak{X}(\tau)JS$. That is because $T_{\frak{X}(\tau)} \symp (2d)=\frak{X}(\tau) \sp(2d)$. From (\ref{Verification2}) and since $\frak{X}(t)$ is symplectic  
            \begin{align*}
                J\Phi(t)\Phi^{-1}(\tau)N\frak{X}^{-1}(t)&=J\frak{X}(t)JS\frak{X}^{-1}(t) \\ 
                &= (\frak{X}^T)^{-1}(t)JJS\frak{X}^{-1}(t) \\ 
                &=(\frak{X}^T)^{-1}(t)(-S)\frak{X}^{-1}(t).
            \end{align*}
        \end{proof}
    \section{Local transition maps}
        \subsection{Normal from along orbit segments} Let $\varphi$ be a diffeomorphism defined on an open set $U \subset M$. The \textit{homogeneous symplectomorphism} $\Psi_\varphi:T^*U \to T^* \varphi(U)$ associated with $\varphi$ is defined as 
            \begin{equation}\label{hom}
                \Psi_{\varphi}(q,p)=\bigg(\varphi(q),\big(D\varphi^{-1}(q)\big)^Tp\bigg).
            \end{equation}

        Moreover, if $g:U \to \mathbb{R}$ is a $C^2$ function, the \textit{vertical symplectomorphism} $\Psi^g:T^*U \to T^*U$ subjected to $g$ is defined as 
            \begin{equation}\label{ver}
                \Psi^g(q,p)=\bigg(q,p+\big(Dg(q)\big)^T\bigg).
            \end{equation}

        A symplectomorphism on $T^*M$ is called \textit{fibered} if it preserves the vertical fibrations. It is known that every fibered symplectomorphism is a composition of vertical and homogeneous symplectomorphisms, see \cite{Aslanithesis} lemma 1.1.3. Composition of vertical and homogeneous symplectomorphisms commute according to the rule $\Psi^g \circ \Psi_\varphi=\Psi_{\varphi} \circ \Psi^{g \circ \varphi}$, see \cite{ShahriarAslani2026JMD}, lemma 2.1.

        In the context of this work, it is necessary to restrict to fibered symplectic change of coordinates, because otherwise $C^2(M)$ and $\mathcal{X}(M)$ would be coordinate dependent. 
        
            \begin{proposition}\label{NormalForm}
                Let $\underline{H}:T^*M \to \mathbb{R}$ be a Hamiltonian, and \\$\underline{\theta}(t)=\big(\underline{Q}(t),\underline{P}(t)\big) \in H^{-1}(c)$ be an orbit of $H$ such that $\dot{\underline{Q}}(0) \ne 0$. There exists $\tau>0$, a neighbourhood $\mU \subset M$ of $Q(0)$, and a $C^1$ function $g:M \to \mathbb{R}$ such that if 
                $$
                    \Upsilon:=\Psi^{-1}_{\varphi} \circ (\Psi^g)^{-1},
                $$ 
                and 
                $$
                    H:=\underline{H} \circ \Upsilon, 
                $$
                then for all $t \in [0,\tau]$ and $q \in \mU$ the following identities hold
                    \begin{itemize}
                        \item 
                            $
                                \Upsilon\big(\underline{\theta}(t)\big)=(te_1,0)
                            $
                        \item   $H(q,0)=c$ 
                        \item   $\partial_pH(q,0)=e_1$, 
                    \end{itemize}
                    where $\Psi_\varphi$ and $\Psi^g$ are introduced in (\ref{hom}, \ref{ver}), and $\{e_1,e_2,\hdots,e_{d+1}\}$ is the canonical basis of $\mathbb{R}^{d+1}$ and $(\mathbb{R}^{d+1})^*$.
            \end{proposition}
                \begin{proof}
                    In a chart near $\underline{\theta}(0)$, we consider the following initial value problem 
                     \begin{equation}\label{ode}
                          \begin{cases}
                            D\varphi\big(\underline{Q}(t)\big)\dot{\underline{Q}}(t)=e_1 \\ 
                            \varphi\big(\underline{Q}(0)\big)=0
                        \end{cases}.
                     \end{equation}
                  Since, by assumption $\dot{\underline{Q}}(0)\ne0$, (\ref{ode}) admits a local solution. It means, there exists an open neighbourhood $U_1 \subset M$ of $\underline{Q}(0)$ and a diffeomorphism $\varphi_1$, defined on $U_1$, that solves (\ref{ode}). \\ 
                  Define $H_1:=\underline{H}\circ\Psi_{\varphi_1}$.

                  Consider the following boundary value problem of
                  Hamilton-Jacobi equation 
                    \begin{equation}\label{HJ}
                        \begin{cases}
                             H_1\big(q, dg(q)\big) - k = 0  \\
    						g(0, \hat{q}) = 0
                        \end{cases}.
    		          \end{equation}
                  By the method of characteristics (see \cite{Evans10}, Theorem 2, Section 3.2.4), there exists a neighbourhood $\hat{U}_2 \subset \{0\} \times \mathbb{R}^d$ of $\hat{q} = 0$, and $\delta > 0$, such that the following boundary value problem of the Hamilton-Jacobi equation has a $C^2$ solution $g$ defined on $U_2:=(-\delta,\delta) \times \hat{U}_2$. \\ 
                  We define $H_2:=H_1 \circ \Psi^{g}$.

                  By the flow-box theorem, there exists diffeomorphism $\varphi_2$ and an open neighbourhood $U_3$ of $q=0$, such that the pushforward of the vector field $\underline{V}(q):=\partial_pH(q,0)$ by $\varphi_2$ defined on $U_3$, i.e. $(\varphi_2^{-1})_*(\underline{X})$, is the unit vector field $e_1$. 
                  
                  In conclusion, $H:=H_2 \circ \Psi_{\varphi_2}$ satisfies the assertions.
                \end{proof}
                Near a non-zero velocity point $\underline{\theta}(t_0)$, the normal form discussed in above proposition converts $\underline{\theta}(t)$ to $(te_1,0)$. Furthermore, the Hessian of the new Hamiltonian (after performing the coordinates change) has the following block form 
                    $$
                        \partial^2_{xx}H(te_1,0)=
                        \begin{bmatrix}
                            0 & 0 \\ 
                            0 & \partial^2_{pp}H(te_1,0)
                        \end{bmatrix}.
                    $$

                This normal form is similar to the one discussed in \cite{ShahriarAslani2026JMD}; see proposition 2.3.
    \subsection{One-parameter family of linearized transition maps} 
          In this section, we denote by $x=(q,p)$ the local coordinates on $T^*M$, moreover, \\$(q_1,q_2,\hdots,q_{d+1})=(q_1, \hat{q})$, $(p_1,p_2,\hdots,p_{d+1})=(p_1,\hat{p})$, and $\hat{x}=(\hat{q},\hat{p})$. 
        Assume that Hamiltonian $H:T^*M \to \mathbb{R}$ and its orbit $(te_1,0):[0,\tau] \to T^*M$ are satisfying the claims of Proposition \ref{NormalForm}. Without loss of generality suppose that $\theta(t) \in H^{-1}(0)$.

        Consider the one-parameter transverse sections $\{q_1=t\}$ to $(te_1,0)$. We study the following one-parameter family of transition maps
            $$
                \mR^t: \{q_1=0\} \cap H^{-1}(0) \to \{q_1=t\} \cap H^{-1}(0), \quad t \in [0, \tau].
            $$

        For a given $t \in [0, \tau]$, $\mR^t$ is defined in a neighbourhood of $(0,0)$ and it maps a point in $\{q_1=0\} \cap H^{-1}(0)$ to a point where the Hamiltonian flow of $H$ meets $\{q_1=t\} \cap H^{-1}(0)$ for the first time. Note that $\mR^0$ is the identity map.

    Let $K$ be an admissible Hamiltonian with respect to $(te_1,0)$, see Definition \ref{adm}. Consider the family of perturbed transition maps 
        $$
            \mR_K^t:\{q_1=0\} \cap (H+K)^{-1}(0) \to \{q_1=t\} \cap (H+K)^{-1}(0), \quad t \in [0,\tau].
        $$

    Because $dH(te_1,0)=\begin{bmatrix}
        0 & e_1
    \end{bmatrix}^T$ and $H(te_1,0)=0$, the tangent space to $H^{-1}(0)$ at $(te_1,0)$ is $\{p_1=0\}$. Furthermore, the tangent space to $\{q_1=t\}\cap H^{-1}(0)$ is nothing but $\{q_1=0,p_1=0\}$. \\ 
    Therefore, the linearization of $\mR_K^t$ at $(q,p)=(0,0)$ is a mapping from \\ $\{q_1=0,p_1=0\}$ to itself. Let us denote this mapping by $L(t)$. Note that  
        $$
            [0,\tau]\ni t \mapsto L(t)
        $$ 
    is valued in $\symp (2d)$.

    \begin{lemma}
        Let $$L(t):\{q_1=0,p_1=0\} \to \{q_1=0,p_1=0\}$$ be the one-parameter family of linearized transition maps introduced above. Then $L(t)$ is the solution of the following system 
            \begin{equation}\label{transition}
                \dot{L}(t)=
                   J\partial^2_{\hat{x}\hat{x}}\big(H+K\big)(te_1,0) L(t), \quad L(0)=I,
            \end{equation}
         where $J=
         \begin{bmatrix}
            0 & I \\ 
            -I & 0
         \end{bmatrix}$, and $K$ is admissible with respect to $(te_1,0)$. 
    \end{lemma}
       
    \begin{proof}
        Let $V$ be the Hamiltonian vector field of $H+K$. Define $$f(q,p):= \frac{1}{\partial_p(H+K)(q,p)} \hspace{1mm},$$
        and $$\tilde{V}:=fV.$$ 
        Let $\tilde{\phi}$ be the flow of $\tilde{V}$. We have 
            \begin{align*}
        		d \tilde{V}(te_1,0)&=f(te_1)dV(te_1,0)+V(te_1,0)df(te_1,0)\\ 
                    &=dV(te_1,0)+[e_1 \hspace{1.2 mm} 0]^T df(te_1,0). \numberthis \label{dVtilde}
            \end{align*}

            Let $\Pi$ be the projection mapping $x \mapsto \hat{x}$. As a matter of fact, $\Pi$ is the $2d \times (2d+2)$ matrix  
               $$
                 \Pi=
                    \begin{bmatrix}
                        \Omega & 0 \\ 
                        0 & \Omega
                    \end{bmatrix}, \quad  
                    \Omega=
                        \begin{pmatrix}
                            0 & 1 & 0 & \hdots & 0 \\
                            0 & 0 & 1 & \hdots & 0 \\
                            \vdots & \vdots & \vdots & \ddots & \vdots \\
                            0 & 0 & 0 & \cdots & 1
                        \end{pmatrix}_{d \times (d+1)}.
               $$
            So, 
                $$
                    \Pi \Pi^T=I_{2d}, \quad \Pi^T\Pi=
                                    \operatorname{diag}
                                    \big(
                                        0,\underbrace{1,\ldots,1}_{d},
                                        0,\underbrace{1,\ldots,1}_{d}
                                    \big).
                $$
           
            Also, we have
                $$
                    L(t)=\Pi d\tilde{\phi}^t\Pi^T.
                $$
            Because $d\tilde{\phi}^t$ preserves $\{q_1=0, p_1=0\}$, we have 
                \[
                    d\tilde{\phi}^t \Pi^T
                    = \Pi^T \Pi d\tilde{\phi}^t \Pi^T.
                \]
            Therefore, 
                    \begin{align*}
                        \dot{L}(t) &= 
                        \Pi \, d\tilde{V} d\tilde{\phi}^t \Pi^T
                        \\ &= 
                        \Pi \, d\tilde{V} \Pi^T \Pi d\tilde{\phi}^t \Pi^T 
                        \\&= 
                        \Pi \, d\tilde{V} \, \Pi^T \, L(t). \numberthis \label{pre-conc}
                    \end{align*}
                By (\ref{dVtilde}), 
                    \begin{equation}\label{conc.}
                         \Pi \, d\tilde{V} \, \Pi^T
                        = \Pi \, dV \, \Pi^T
                        = \partial^2_{\hat{x}\hat{x}}\big(H+K\big)(te_1,0).
                    \end{equation}
                Equations (\ref{pre-conc}, \ref{conc.}) conclude the proof.   
    \end{proof}
    \subsection{Equation (\ref{transition}) viewed as a bilinear control problem in $\symp(2d)$} 
    We may write (\ref{transition}) as
            \begin{equation}\label{transition2}
                \dot{L}(t)=
                    \begin{bmatrix}
                        DF(te_1) & \partial_{\hat{p}\hat{p}}^2H(te_1,0) \\ 
                        -\partial^2_{\hat{q}\hat{q}}u(te_1) & -\big(DF(te_1)\big)^T
                    \end{bmatrix}L(t), \quad L(0)=I.
            \end{equation}
         Note that $\partial^2_{\hat{p}\hat{p}}K(te_1,0)=0$. 
    
         Our aim is to re-write (\ref{transition2}) in the form of (\ref{CP}). Let 
         $$  B_{ij}
            =
             \begin{bmatrix}
                0 & 0 \\ 
                E(ij) & 0
             \end{bmatrix},
         $$
         where $E(ij)$, for $i,j \in \{1,2,\hdots,d\}$, is the symmetric matrix that its $ij$ and $ji$ entries are $1$, and other entries are zero. 
         
         Let
            $$
             C_{ij}
            =
             \begin{bmatrix}
                    G(ij) & 0 \\ 
                    0 & -G^T(ij)
                 \end{bmatrix},
            $$
         where $\{G(ij)\}_{i,j \in\{1,2,\hdots,d\}}$ is a basis for $\mathbb{M}(d)$, the set of all $d \times d$ matrices.  
         
         Consider   
         $$
            v_{ij}(t):=
                \begin{cases}
                    -\frac{1}{2}\partial^2_{\hat{q}_i\hat{q}_j}u(te_1) &  i \ne j  \\
                    -\partial^2_{\hat{q}_i\hat{q}_j}u(te_1) & i=j
                \end{cases},
         $$
         and 
            $$
                w_{ij}(t):=\partial_{q_j}F_i(te_1),
            $$
        where $F=\begin{bmatrix}
            F_1 & F_2 & \hdots & F_d
        \end{bmatrix}^T$. 
        
        Then, we have 
            \begin{small}
                \begin{equation} \label{CP'}
                    \begin{aligned}
                        &\dot{L}(t)=
                            \begin{bmatrix}
                                0 & A(t) \\
                                0 & 0 
                            \end{bmatrix}
                        L(t)+\bigg(\sum_{i=1}^k v_i(t)B_i(t)+\sum_{i=1}^k w_i(t)C_i(t)\bigg)L(t), \quad A(t)=\partial^2_{\hat{p}\hat{p}}H(te_1,0),  \\
                        &L(0)=I. 
                    \end{aligned}
                \end{equation}
            \end{small}
              
            \subsubsection{Restriction to admissible magnetic-plus-potential Hamiltonians with respect to $(te_1,0)$} A magnetic-plus-potential Hamiltonian $K(q,p)=\langle F(q),p \rangle +u(q)$ is admissible with respect to $(te_1,0)$ if
                \begin{itemize}
                   \item[(1)] $u(te_1) = 0$, and $Du(te_1)   = 0$,
                    \item[(2)]  $F(te_1)= 0$.
                \end{itemize}
            Note that $(\partial_q \langle F(q),p \rangle)|_{(te_1,0)}=0$, since it is linear with respect to $p$; therefore, we don't need to put further conditions on $DF$ in order to make $K$ admissible with respect to $(te_1,0)$. 
            
            With conditions (1) and (2) above, it is easy to see that the Hamiltonian vector field of $H+K$ along $(te_1,0)$ coincides with 
            $\begin{bmatrix}
                \partial_pH(te_1,0) & -\partial_qH(te_1,0)
            \end{bmatrix}^T$. Hence, $H+K$ admits $\theta=(te_1,0)$ as an orbit segment.

            \subsection{Controllability} We use Proposition \ref{prop.cont.1} to study the controllability of the end-point mapping subjected to \ref{CP'}. \\
            
            \noindent \textbf{Assumption 2.} There exists $ \bar{t} \in [0,\tau]$ such that $A(\bar{t})$ is invertible.
            \begin{proposition}\label{PropCont2}
                The end-point mapping subjected to the control problem (\ref{CP'}) is controllable at first-order (see Definition \ref{def.cont}) if Assumption 2 stated above holds. 
            \end{proposition}
                  \begin{proof}
                    Define 
                    \begin{equation}
                         \begin{aligned}
                             R^1_{ij}(t)&:=B_{ij}+C_{ij}=
                            \begin{bmatrix}
                                G(ij) & 0 \\ 
                                E(ij) & -G^T(ij)
                            \end{bmatrix}, \\ 
                            R^2_{ij}(t)&:=[R^1_{ij},Y(t)]+\dot{R}_{ij}^1(t).
                        \end{aligned}
                    \end{equation}
               We compute $R^2_{ij}(t)$. Note that $\dot{R}_{ij}^1(t)=0$, so we have  
               \begin{small}
                          $$
                             R^2_{ij}(t)=[R^1_{ij},Y(t)]=R^1_{ij}Y(t)-Y(t)R^1_{ij}=
                                 \begin{bmatrix}
                                     A(t)E(ij) & -G(ij)A(t)-A(t)G^T(ij) \\  0 & E(ij)A(t)
                                 \end{bmatrix}.
                        $$
                    \end{small}
                  Since $G(ij)$ is a basis for $\mathbb{M}(d)$,
                    \begin{small}
                          $$
                            Z_{ij}(t):=\begin{bmatrix}
                                0 & -G(ij)A(t)-A(t)G^T(ij) \\ 
                                0 & 0
                            \end{bmatrix} \in \spann \big\{R^1_{ij}(t),R_{ij}^2(t) \mid i,j \in \{1,2, \hdots d\} \big\}.                    
                        $$
                    \end{small}
                     Therefore, it is enough to show that there exists $\bar{t} \in [0,\tau]$ such that 
                        \begin{small}
                            \begin{equation}\label{spannnn}
                                \spann \big\{R^1_{ij},Z_{ij}(\bar{t}) \mid i,j \in \{1,2,\hdots,d\}\big\}=  \sp(2d).
                            \end{equation}
                        \end{small}
                        
                    Any matrix $W \in \sp (2d)$ has the following block form 
                        $$ 
                            W=
                                \begin{bmatrix}
                                    W_{11} & W_{12} \\ 
                                    W_{21} & -W_{11}^T
                                \end{bmatrix}, \quad W_{11} \in \mathbb{M}(d), \quad \text{$W_{12}$ and $W_{21}$ are symmetric}.
                        $$
                    Hence, we conclude (\ref{spannnn}) by showing that there exists $\bar{t} \in [0,\tau]$ such that 
                        $$
                            \spann \big\{Z_{ij}(\bar{t}) \mid i,j \in \{1,2,\hdots,d\}\big\}=
                                \begin{bmatrix}
                                    0 & \mathbb{S}(d) \\
                                    0 & 0
                                \end{bmatrix},
                        $$   
                    where $\mathbb{S}(d)$ denotes the set of symmetric $d \times d$ matrices. 

                    Let $\bar{t} \in [0,\tau]$ be given such that $A(\bar{t})$ is invertible. For a given $S \in \mathbb{S}$, consider the matrix $V:=-\frac{1}{2}SA^{-1}(\bar{t})$. Obviously, $V \in \spann \big\{G_{ij} \mid i,j \in \{1,2,\hdots,d\}\big\}=\mathbb{M}(d)$. And, we have 
                        $$  
                            -VA(\bar{t})-A(\bar{t})V^T=S.
                        $$
                \end{proof}
                \begin{remark}\label{remark15}
                    If $\mY$ and $\mR$ are two vector fields on $TT^*M$, then their Lie bracket can be written as 
                         $$
                            [\mR,\mY]=\partial_t|_{t=0}e_*^{-t\mR}\mY.
                         $$
                    So, the differentiability of $\mR$ and $\mY$ is assumed when a Lie bracket is performed. \\ See section 2.3 of \cite{Agrachevbook} for a more detailed study of Lie brackets. 

                    Our study is restricted to $C^2$ Hamiltonians, so the linearization of the Hamiltonian (denoted by $Y$) is $C^1$, and we are only allowed to do one Lie bracket $[R^1_{ij},Y]$ which is the case in the above proof. \\ 
                    Writing $R^3_{ij}=\big[[R^2_{ij},Y],Y\big]$ is meaningful only if $Y$ is $C^2$. And, as the proof of the above proposition illustrates, such nested Lie brackets are not needed to prove Proposition \ref{PropCont2}. 
                \end{remark}
                \section{Proofs of Theorem \ref{thmconvex} and Theorem \ref{thmnonconvex}}
                Let $H:T^*M \to \mathbb{R}$ be a $C^2$ Hamiltonian such that $\partial^2_{pp}H(q,p)$ is non-degenerate for all $(q,p) \in T^*M$. Assume that $\theta(t): [0,T] \to T^*M$ is a neat orbit of $H$. So, $\theta$ admits a neat time $t_0 \in (0,T)$.

               Now we prove Lemma \ref{neatopen}. The analogue of the lemma for convex Hamiltonians has been proved in \cite{Ber24}, see lemma 8. Proofs are similar. 

               \begin{proof}[Proof of Lemma \ref{neatopen}]
                   Let $\theta(t)=\big(Q(t),P(t)\big)$. Recall that time $t_b \in [0,T]$ is called brake time if $\theta(t_b)$ is not a stationary point and $\dot{Q}(t_b)=0$. 
                   Due to fiber-wise non-degeneracy, there are finitely many brake times along the orbit $\theta$(t). If $\dot{Q}(t_b)=0$, then $$\ddot{Q}(t_b)=\partial^2_{pp}H\big(Q(t_b),P(t_b)\big)\dot{P}(t_b)\ne 0,$$ as $\partial^2_{pp}H\big(Q(t_b),P(t_b)\big)$ is non-degenerate and $\dot{P}(t_b) \ne 0$ (because $\theta(t_b)$ is not a stationary point).  

                   Let $s_n$ be a sequence of non-neat times of $\theta(t)$, and assume that $s_n$ converges to the limit $s$. We will show that $s$ is not  a neat time. \\ 
                   Since $\theta(t)$ admits only finitely many brake times, by taking a subsequence, we may assume that all the points $Q(s_n)$ are self-intersection points. So, there exists a sequence $\tilde{s}_n$ such that $\tilde{s}_n \ne s_n$ and $Q(s_n)=Q(\tilde{s}_n)$. By taking a subsequence, we assume that $\tilde{s}_n$ converges to $\tilde{s}$. In this way, $Q(s)=Q(\tilde{s})$. If $s \ne \tilde{s}$, then $Q(s)$ is a self-intersection point. At the other hand, if $s= \tilde{s}$, then 
                        $$
                            \Delta_n\int_0^1 \dot{Q}(s_n-r\Delta_n)dr=Q(s_n)-Q(\tilde{s}_n)=0, \qquad \Delta_n=s_n-\tilde{s}_n.
                        $$
                    Therefore, because $\Delta_n \ne0$, we have $\int_0^1 \dot{Q}(s_n-r\Delta_n)dr=0$. Tending $n$ to infinity implies that $\dot{Q}(s)=0$, which means $s$ is a brake time. 
                \end{proof}
                    By the above lemma, there exists an interval $[t_0, \tau ] \subset [0,T]$ such that all the points $\{\theta(t) \mid t \in [t_0,\tau]\}$ are neat.  \\ 
                    Note that since $t_0$ is a neat time, $\partial_pH\big(\theta(t_0)\big) \ne 0$. So, we can apply the normal coordinates introduced in Proposition \ref{NormalForm} near $\theta(t_0)$. We may revise the choice of $\tau$ if necessary so the normal form holds along $\theta(t)|_{[t_0,\tau]}$.

                    Without loss of generality, assume that $\theta(t) \in H^{-1}(0)$. Consider the local transition map 
                        $$
                            \mathcal{R}_K^\tau: \{q_1=t_0\} \cap (H+K)^{-1}(0) \to \{q_1=\tau\} \cap (H+K)^{-1}(0),
                        $$
                    where $K \in \Adm_{\theta}([t_0,\tau])$. 

                    By Proposition \ref{prop.cont.1} and Proposition \ref{PropCont2}, if Assumption 2 holds, the mapping 
                        $$
                            \Adm_{\theta}([t_0,\tau]) \ni K \to d\mathcal{R}^\tau_K(t_0,0) \in \symp(2d)
                        $$
                    is a submersion at $K \equiv 0$. 

                    Let 
                    $$
                        \mT_K: \Lambda_0 \cap (H+K)^{-1}(0) \to  \Lambda_T \cap (H+K)^{-1}(0)
                    $$ 
                    be the transition map with respect to $\theta(t):[0,T] \to T^*M$ and the Hamiltonian vector field of $H+K$, where $\Lambda_0$ and $\Lambda_T$ are two transverse sections to $\theta(t)$ at $t=0$ and $t= T$. And, let 
                        $$
                        \mathcal{I}_1:\Lambda_0 \cap (H+K)^{-1}(0) \to \{q_1=t_0\} \cap (H+K)^{-1}(0)
                        $$
                    be the transition map between $\Lambda_0$ and $\{q_1=0\}$. Moreover, let 
                        $$
                            \mI_2: \{q_1=T\} \cap (H+K)^{-1}(0) \to \Lambda_T \cap (H+K)^{-1}(0)
                        $$ 
                    be the transition map between $\{q_1=\tau\}$ and $\Lambda_T$. 
                    
                    Note that because $K \in \Adm_\theta([t_0,\tau])$, both of the transition maps $\mI_1$ and $\mI_2$ are independent of $K$. That is to say, $\mI_1$ and $\mI_2$ will remain unperturbed after adding $K \in \Adm_\theta([t_0,\tau])$ to the Hamiltonian $H$. Therefore, because $\mT_K=\mI_1 \circ \mR^\tau_K \circ \mI_2$, 
                    we conclude that the mapping 
                        $$
                            \Adm_{\theta}([t_0,\tau]) \ni K \to d\mT_K(0) \in \symp(2d)
                        $$
                    is a submersion at $K \equiv 0$.  
                    
                    Hence, there exists a $\delta$-neighbourhood $\mathcal{B}_\delta(0)$ of $K \equiv 0$ in the set of all $C^2$ magnetic-plus-potential Hamiltonians defined on $T^*M$ such that
                        $$
                            \mathcal{B}_\delta(0) \cap \Adm_{\theta}([t_0,\tau]) \ni K \to d\mT_K(0) \in \symp(2d)
                        $$
                    is an open mapping. 

                       \begin{remark} \label{remark16}
                            Note that if $\theta(t)$ is not neat, then the outer transition mappings $\mathcal{I}_1$ and $\mathcal{I}_2$ are not independent of the perturbation $K$. This explains the complication if neatness is not assumed.    
                        \end{remark}

                    It remains to verify whether Assumption 2 follows from suppositions of Theorem \ref{thmconvex} and Theorem \ref{thmnonconvex}:
                   
                    \subsection{Proof of Theorem \ref{thmconvex}}
                        Because $H$ is assumed to be convex, i.e. $\partial^2_{pp}H(q,p)$ is positive-definite for all $(q,p) \in T^*M$, the matrix $A(t):= \partial_{\hat{p}\hat{p}}^2H(te_1,0)$ is invertible for all $t \in [t_0,\tau]$. Therefore, Assumption 2 holds. 
                    \subsection{Proof of Theorem \ref{thmnonconvex}} 
                        As $\Gamma_H$ is closed and by assumption $\theta(t)$ is not contained in $\Gamma_H$, there exists $t_1 \in [t_0,\tau]$ such that $\theta(t_1) \notin \Gamma_H$. So, if $A(t):= \partial_{\hat{p}\hat{p}}^2H(te_1,0)$, 
                            $$
                                \begin{vmatrix}
                                    \partial_{pp}^2H(t_1e_1,0) & \big(\partial_pH(t_1e_1,0)\big)^T \\ 
                                    \big(\partial_pH(t_1e_1,0)\big) & 0
                                \end{vmatrix}
                                =\begin{vmatrix}
                                    * & * & 1 \\ 
                                    * & A(t_1)& 0 \\ 
                                    1 & 0 & 0
                                \end{vmatrix}\ne 0,
                            $$
                        which implies that $A(t_1)$ is invertible.  
                \section{Proofs of Proposition \ref{pert.Gamma} and Proposition \ref{finalCor.}} 
                    Let $\underline{H}:T^*M \to \mathbb{R}$ be a given Hamiltonian such that $\partial_{pp}^2\underline{H}(q,p)$ is non-degenerate for all $(q,p)\in T^*M$. Given $F \in \mathcal{X}(M)$, define $\Omega_F: T^*M \to \mathbb{R}$ as 
                        \begin{align*}
                            \Omega_F(x)&:=
                                \begin{vmatrix}
                                    \partial^2_{pp}\underline{H}(x) & \big(\partial_p\underline{H}(x)+F(q)\big)^T \\
                                    \partial_p\underline{H}(x)+F(q) & 0
                                \end{vmatrix}\\&=\big(\partial_p\underline{H}(x)+F(q)\big)\partial^2_{pp}\underline{H}(x)\big(\partial_p\underline{H}(x)+F(q)\big)^T. \numberthis \label{omega}
                        \end{align*}
                     \begin{lemma}\label{lem15}
                         Consider the mapping $\Upsilon: \mS \to \mathbb{R}$ defined as 
                            $$
                                (x,F) \mapsto \Omega_F(x),
                            $$
                        where $\Omega_F$ is defined (\ref{omega}), and 
                            \begin{equation}\label{non.deg.cond}
                                 \mS:=\big\{(x,F) \in T^*M \times \mathcal{X}(M)\mid \partial_p\underline{H}(x)+F(q) \ne 0\big\}.
                            \end{equation}
                        For a given $(x_0,F_0) \in \mS$, where $x_0=(q_0,p_0)$, the mapping $\Upsilon$ is transverse to $\{0\}$ at $(x_0,F_0)$.
                     \end{lemma}   
                     \begin{proof}
                         Consider the variation of $\Upsilon$ with respect to $F$ at $(x_0,F_0)$ as the mapping 
                         $$
                             \delta_F\Upsilon(x_0,F)|_{F_0}:T_{F_0}\mathcal{X}(M) \to \mathbb{R}.
                         $$ 
                         It is enough to show that $ \delta_F\Upsilon(x_0,F)|_{F_0}$ is onto. 

                         Since $\partial_{pp}^2\underline{H}(x_0)$ is symmetric, we have 
                            $$
                                \delta_F\Upsilon(x_0,F)|_{F_0}=\big(\partial_p\underline{H}(x_0)+F(q_0)\big)\partial^2_{pp}\underline{H}(x_0)\big(\delta F_0(q_0)\big)^T, 
                            $$
                         where we denoted by $\delta F_0$ the infinitesimal variation of $F_0$. Note that $\delta F_0 \in T_{F_0}\mathcal{X}(M)$, and $T_{F_0}\mathcal{X}(M)$ is isomorphic to $\mathcal{X}(M)$.

                        Let $c \in \mathbb{R}$ be given. As $(x_0,F_0) \in \mS$, and the kernel of $\partial_{pp}^2H(x_0)$ is $\{0\}$, we can find $\delta F_0 \in T_{F_0}\mathcal{X}(M)$ such that $\delta_F\Upsilon(x_0,F)|_{F_0}=c$. 
                     \end{proof}
                     Let $\Pi:T^*M \times \mathcal{X}(M) \to \mathcal{X}(M)$ be the projection mapping $(x,F) \mapsto F$. This mapping is Fredholm. Recall that as $M$ is compact, $\mathcal{X}(M)$  is a Banach space. So, the Sard-Smale theorem can be applied to $\Pi$ restricted to a submanifold of $T^*M \times \mathcal{X}(M)$. Therefore, the \textit{parametric transversality theorem} holds for mappings from $T^*M \times \mathcal{X}(M)$ to $\mathbb{R}$.
                     
                     By parametric transversality theorem and Lemma \ref{lem15} above, for a generic $F \in \mS$, the mapping $\Omega_F$ is transverse to $\{0\}$; therefore, for a generic $F \in \mS$ the zero level set $\Omega_F^{-1}(0)$ is a closed submanifold of co-dimension 1.
                       
                    \begin{lemma}\label{lem16}
                        Let $\Omega_F$ be the mapping introduced in (\ref{omega}). Given $x_0 \in T^*M$, there exists an open neighbourhood $U$ of $x_0$ and an open dense subset $\mathcal{N}^3 \subset \Pi(\mS) \cap \mathcal{X}(U)$ (where $\mS$ is defined in (\ref{non.deg.cond})) such that for each $F \in \mathcal{N}^3$, $\Omega^{-1}_F(0)\cap U$ is transverse to the vertical bundle of $T^*M$. 
                    \end{lemma}
                        \begin{proof}
                              As $\partial^2_{pp}\underline{H}(x)$ is symmetric, we have 
                        \begin{small}
                            \begin{align*}
                                \partial_p\Omega_F(x)&=2[\partial_{pp}^2\underline{H}(x)]^2\big(\partial_p\underline{H}(x)+F(q)\big)^T \\ &+ \big(\partial_p\underline{H}(x)+F(q)\big)\bigg(\sum_{i=1}^{d+1} \partial_{p_i}\partial^2_{pp}H(x)\bigg)\big(\partial_p\underline{H}(x)+F(q)\big)^T.
                            \end{align*}
                        \end{small}
                        
                        Let 
                            $$
                                \mathbf{b}(x):= \big(\partial_p\underline{H}(x)+F(q)\big)\bigg(\sum_{i=1}^{d+1} \partial_{p_i}\partial^2_{pp}\underline{H}(x)\bigg)\big(\partial_p\underline{H}(x)+F(q)\big)^T.
                            $$
                         Since $2[\partial^2_{pp}\underline{H}(x)]^2$ is non-degenerate for all $x \in T^*M$, the following linear system admits a unique solution 
                            $$
                                2[\partial^2_{pp}\underline{H}(x)]^2\mathbf{v}(x)=-\mathbf{b}(x). 
                            $$
                            
                         Let $\mathbf{v}(x)$ be the solution of the above system, then given $x_0=(q_0,p_0) \in T^*M$, there exists an open neighbourhood $U$ containing $x_0$ such that the following non-equality
                            \begin{equation}\label{nonequality}
                                 \partial_p\underline{H}(x)+F(q)\ne \mathbf{v}(x), \quad x=(q,p) \in U,
                            \end{equation}
                          holds for a generic $F \in \Pi(\mS) \cap \mathcal{X}(U)$. More precisely, there exists an open and dense subset $\mathcal{N}^3(x_0) \subset  \Pi(\mS) \cap  \mathcal{X}(U)$ such that (\ref{nonequality}) is satisfied whenever $F \in \mathcal{N}^3(x_0)$.
                          
                        \end{proof}
                        \subsection{Proof of Proposition \ref{pert.Gamma} and Proposition \ref{finalCor.}} 
                        Let $x_0=(q_0,p_0) \in T^*M$ be given. There exists an open neighbourhood $U \subset T^*M $ of $x_0$ and an open dense subset $\mN^1 \subset \mathcal{X}(U)$, such that, for all $F \in \mN^1$, if $x \in U$ we have $(x,F) \in \mS$ (where $\mS$ is given in (\ref{non.deg.cond})). 
                        
                        By Lemma \ref{lem15} and parametric transversality theorem, there exists an open and dense subset $\mN^2 \subset \mathcal{X}(U)$ (we revise the choice of an open neighbourhood $U$ if necessary) such that for all $F \in \mN^1 \cap \mN^2$, the subset $\Omega^{-1}_F(0) \cap U\subset T^*M$ is a closed submanifold of co-dimension 1. If $x_0 \notin \Omega^{-1}_F(0) \cap U$, that  means $\Gamma_{\underline{H}+\langle F,p \rangle} \cap U$ is empty. If $x_0 \in \Omega^{-1}_F(0) \cap U$, then by Lemma \ref{lem16}, there exists an open and dense subset $\mN^3 \subset \Pi(S)$ such that for all $F \in \mN^3 \cap \mathcal{X}(U)$, the local level set $\Omega^{-1}_F(0) \cap U$ is transverse to the vertical bundle up to revising the choice of the neighbourhood $U$. 
                        
                        So, for $F\in \mN^1 \cap \mN^2 \cap \mN^3$, the intersection $\Gamma_{\underline{H}+\langle F,p \rangle} \cap U$ satisfies Assumption 1. Proposition \ref{pert.Gamma} is derived. 

                        To prove Proposition \ref{finalCor.}, we just need to show that $\partial_p\underline{H}(x_0)+F(q_0)\ne 0$ for a generic $F \in \mathcal{X}(U)$. This is already given above, $\mN^1$ is the desired generic subset. The Proposition \ref{finalCor.} then follows by Proposition \ref{pert.Gamma} and Proposition \ref{generic}.

                        \par \vspace{5mm}
                        \noindent \textbf{Acknowledgement.} The results of this work are not driven by Large Language Models.

      \printbibliography
      \nocite{arbieto2016genericpropertiesmagneticflows}
\end{document}